\documentclass[12pt]{amsart}
\usepackage{enumerate}
\usepackage{geometry}                
\usepackage{graphicx}
\usepackage{amssymb}
\usepackage{epstopdf}
\usepackage{xcolor}
\usepackage{xfrac}
\usepackage{hyperref}
\usepackage{zref-user,refcount,xparse}

\makeatletter
\newcounter{localref}

\AtBeginDocument{%
  \NewCommandCopy\originalref\ref
  \RenewDocumentCommand\ref{s m}{%
    \IfBooleanTF{#1}{\originalref*{#2}}{%
      \stepcounter{localref}%
      \zlabel{localref-\thelocalref}%
      \begingroup
      \edef\herepage{%
        \zref@extractdefault{localref-\thelocalref}{page}{unknown}}%
      \edef\therepage{\getpagerefnumber{#2}}%
      \ifx\herepage\therepage
        \originalref*{#2}%
      \else
        \originalref{#2}%
      \fi
      \endgroup
    }%
  }%
}
\makeatother

\hypersetup{linktoc=none}

\makeatletter
\renewcommand{\l@subsection}{\@tocline{2}{0pt}{2.5pc}{5pc}{}}
\makeatother

\edef\restoreparindent{\parindent=\the\parindent\relax}
\usepackage{parskip}
\restoreparindent


\title[]{On Gabriel's convexity theorem and zeros in the extended Selberg class}
\author{Kevin Smith}
\newtheorem*{theorem*}{Theorem}
\newtheorem*{lemma*}{Lemma}
\newtheorem*{definition*}{Definition}
\newtheorem*{proposition*}{Proposition}

\newtheorem*{corollary*}{Corollary}
\newtheorem*{conjecture*}{Conjecture}
\newtheorem{lemma}{Lemma}
\newtheorem{corollary}{Corollary}
\newtheorem{theorem}{Theorem}

\newtheorem{definition}{Definition}

\newtheorem{hypothesis}{Hypothesis}

\numberwithin{equation}{section}

\begin{document}

\maketitle

\begin{abstract}
We prove a weighted analogue of Gabriel's convexity theorem and some consequences for the extended Selberg class in connection with the Lindel\"of hypothesis. In particular, under the zero-density hypothesis of Bombieri and Friedlander, we show that power savings for the frequencies of polynomially large values on the critical line and of short intervals containing $\gg \log T$ zeros off the line are equivalent.
\end{abstract}

\section{Introduction}
Gabriel's convexity theorem \cite{Gab} tells us that if $g(s)$ is analytic in $\rho\leq \sigma\leq \tau$, $g(s)=o(1)$ uniformly in the strip,
\begin{eqnarray}\label{gab}
\|g_{\sigma}\|_{p}=\left(\int_{-\infty}^{\infty}|g(\sigma+it)|^{p}dt\right)^{1/p}\hspace{1cm}(p>0),\nonumber
\end{eqnarray}
\begin{eqnarray}\label{p}
p=\phi q+(1-\phi)r,\hspace{0.5cm}0\leq \phi\leq 1,\hspace{0.5cm}\textrm{and}\hspace{0.5cm}\phi=\frac{\tau-\sigma}{\tau-\rho}
\end{eqnarray}
then
\begin{eqnarray}\label{gab2}
\|g_{\sigma}\|_{1/p}\leq \|g_{\rho}\|^{\phi}_{1/q}\|g_{\tau}\|^{1-\phi}_{1/r}
\end{eqnarray}
in which the means need not be finite. The relation (\ref{p}) says that if
\begin{eqnarray}\label{linear}
L(x)=\frac{r-q}{\tau-\rho}(x-\rho)+q\hspace{0.5cm}\textrm{then}\hspace{0.5cm}L(\sigma)=p,\hspace{0.5cm}L(\rho)=q,\hspace{0.5cm}L(\tau)=r
\end{eqnarray}
and in applications one often wants to relax the assumptions on $g$. For instance, Ingham's zero density estimate for the Riemann zeta function \cite{Ing1} depends on the deduction that if  $f$ is polynomially bounded in the strip and $p,q,r,\sigma,\rho,\tau$ are fixed then 
\begin{eqnarray}\label{ing}
\left(\int_{-T}^T |f(\sigma+it)|^{1/p}dt\right)^p\ll \left(\int_{-T}^T |f(\rho+it)|^{1/q}dt\right)^{\phi q} \left(\int_{-T}^T |f(\tau+it)|^{1/r}dt\right)^{(1-\phi)r},\nonumber\\
\end{eqnarray}
which is obtained by introducing exponentially decaying weights in (\ref{gab2}). In \S\ref{gabs} here we deduce a similar corollary for polynomially weighted $L^p$ means with some uniformity in the parameters.

\begin{corollary}\label{th1}Let $f$ be analytic and polynomially bounded in the strip $\rho\leq \sigma\leq \tau$, 
\begin{eqnarray}
\mu(\sigma)=\lim_{T\rightarrow\infty}\frac{\max_{|t|\leq T}\log |f(\sigma+it)|}{\log T}\geq 0\nonumber
\end{eqnarray}
\begin{eqnarray}\label{conds}
c>\frac{\tau-\rho}{1-\frac{\min(q,r)}{\max(q,r)}},\hspace{0.5cm}\delta=c\frac{\left|q-r\right|}{\tau-\rho},\hspace{0.5cm}J_{p}(\alpha,\delta)=\left|\log\frac{\Gamma\left(\frac{1}{2}+\frac{\alpha}{2}\left(\delta+p\right)\right)}{\Gamma\left(\frac{1}{2}+\frac{\alpha}{2}\left(\delta-p\right)\right)(\alpha\delta/2)^{\alpha p}}\right|\nonumber\\
\end{eqnarray}
and
\begin{eqnarray}\label{weighted}
\|f_{\sigma}\|_{c,p,\alpha}=\left(\int_{-\infty}^{\infty}|f(\sigma+it)|^{p}\frac{dt}{|c+it|^{\alpha}}\right)^{1/p}\hspace{1cm}\left(p>0\right).\nonumber
\end{eqnarray}
Then 
\begin{eqnarray}\label{wg3}
\|f_{\sigma}\|_{c,1/p,\alpha}\leq K_{p,q,r,\alpha,\delta} \|f_{\rho}\|^{\phi}_{c,1/q,\alpha}\|f_{\tau}\|^{1-\phi}_{c,1/r,\alpha}\hspace{1cm}\left(\alpha> \max\left(\frac{\mu(\rho)}{q},\frac{\mu(\tau)}{r}\right)\right)\nonumber\\
\end{eqnarray}
in which 
\begin{eqnarray}\label{K}
K_{p,q,r,\alpha,\delta}=\exp\Big(J_p(\alpha,\delta)+\phi J_q(\alpha,\delta)+(1-\phi)J_r(\alpha,\delta)\Big)\leq \left(\frac{e}{2}+\frac{e}{2\alpha \delta}\right) ^{2\alpha p}.\nonumber\\
\end{eqnarray}
\end{corollary}

When $\rho\rightarrow \tau$ the inequality (\ref{wg3}) reduces to ordinary log-convexity of $L^p$ means because $J_p(\alpha,\delta)\ll \delta^{-2}$ as $\delta\rightarrow\infty$ by Stirling's formula. However, if $\tau-\rho$ remains bounded below and $q \rightarrow r$ then $c\rightarrow\infty$ in (\ref{conds}). This is necessary because then $p\sim q\sim r$ may be so small that the weight concentrates on the real line when $\alpha$ is large, but of course $\log |f(\sigma)|$ is not convex in general. Thus Corollary \ref{th1} is rather different from classical convexity results, which assert log-convexity of means and suprema on lines and circles but not locally.

Given the upper bound (\ref{K}) we may comfortably take $\alpha\ll 1/p$ so that (\ref{wg3}) becomes
\begin{eqnarray}\label{wg4}
\|f_{\sigma}\|_{c,1/p,\alpha}\ll \|f_{\rho}\|^{\phi}_{c,1/q,\alpha}\|f_{\tau}\|^{1-\phi}_{c,1/r,\alpha}\hspace{0.5cm}\left(\max\left(\frac{\mu(\rho)}{q},\frac{\mu(\tau)}{r}\right)<\alpha\ll \frac{1}{p}\right).\nonumber\\
\end{eqnarray}
Throughout the remainder of this paper we will assume $f$ staisfies the following general properties:

\begin{enumerate}[(a)]
\item\label{c}{$f(s)$ is bounded when $\sigma>1+\delta$ (for any fixed $\delta>0$) and $1/f(s)$ is bounded when $\sigma\geq \sigma_0$.}
\item\label{a}{$f(s)$ is analytic when $\sigma\geq a$ $(a< 0)$ except possibly for a pole at $s=1$.}
\item\label{b}{$0<\mu(a)<\infty$.}
\end{enumerate}
These assumptions ensure that the convex function $\mu(\sigma)$ is non-increasing and that the weighted $L^p$ abscissae
\begin{eqnarray}\label{def}
\sigma_{p}(\alpha)=\inf\left\{\sigma<1:\|f_{\sigma}\|_{c,p,\alpha}<\infty\right\}\hspace{1cm}(1<\alpha\leq \mu(a)/p)\nonumber
\end{eqnarray}
are well-defined. In particular, setting
\begin{eqnarray}\label{bdef}
b=\min\{\sigma\leq 1:\mu(\sigma)=0\}\hspace{1cm}\textrm{and}\hspace{1cm}\mu^{-1}(\alpha)=\{a\leq \sigma<  b:\mu(\sigma)=\alpha\},\nonumber\\
\end{eqnarray}
we have
\begin{eqnarray}\label{lembound}
a\leq \mu^{-1}\left(\frac{\alpha}{p}\right)\leq \sigma_{p}(\alpha)\leq \mu^{-1}\left(\frac{\alpha-1}{p}\right)< b
\end{eqnarray}
by the lemma on page 4 in \cite{KS}. Therefore the $\sigma_p(\alpha)\rightarrow b$ monotonically when $p\rightarrow\infty$ since $\|f_{\sigma}\|_{c,p,\alpha}\ll\|f_{\sigma}\|_{c,r,\alpha}$ $(p\leq r)$ by H\"older's inequality. Also, the lower bound in  (\ref{lembound}) ensures that for
\begin{eqnarray}
\rho=\sigma_{1/q}(\alpha)+\epsilon\hspace{1cm}\textrm{and}\hspace{1cm}\tau=\sigma_{1/r}(\alpha)+2\epsilon\hspace{1cm}(\epsilon>0)\nonumber
\end{eqnarray}
the condition $\alpha>\max(\mu(\rho)/q,\mu(\tau)/r)$ in (\ref{wg4}) is met. Therefore
\begin{eqnarray}
\sigma_{1/p}(\alpha)&\leq& \sigma\nonumber\\
&=&\frac{\tau-\sigma}{\tau-\rho}\left(\sigma_{1/q}(\alpha)+\epsilon\right)+\frac{\rho-\sigma}{\rho-\tau}\left(\sigma_{1/r}(\alpha)+2\epsilon\right)\hspace{1cm}(\epsilon>0)\nonumber
\end{eqnarray}
so
\begin{eqnarray}
\sigma_{1/p}(\alpha)\leq \frac{r-p}{r-q}\sigma_{1/q}(\alpha)+\frac{q-p}{q-r}\sigma_{1/r}(\alpha)\nonumber
\end{eqnarray}
which reveals a general fact.  

\begin{corollary}\label{co1}The abscissae $\sigma_{1/p}(\alpha)$ and $\sigma_{1/p}(1+\alpha/p)$ are convex in both $p>0$ and $1<\alpha\leq \mu(a)/p$ or $0<\alpha\leq \mu(a)-p$, respectively.
\end{corollary}

In the $p$-aspect, Corollary \ref{co1} appears to be new and has consequences for general Dirichlet series. For instance, noting that  for any real-valued function $g$ convexity of $g(1/p)$ and $pg(p)$ are equivalent and taking $\alpha=2$, Helson's theorem \cite{Hel}  immediately gives: 

\begin{corollary}\label{co2}Let $b_k\geq 0$ $(k\in\mathbb{N})$ be the abscissae of convergence of $f^k(s)=\sum_{n\geq 1}a_{n,k} n^{-s}$ and $\mu(0)\geq 1/2$. Then the sequence $kb_k$ is convex.
\end{corollary}

Our main application here will be to Dirichlet series belonging to a variant of the extended Selberg class:
\begin{hypothesis}[Extended Selberg class $+$ bounded reciprocal when $\sigma\geq \sigma_0$]\label{h3} Assume that
\begin{eqnarray}
f(s)=\sum_{n\geq 1} \frac{a_n}{n^{s}}\hspace{1cm}(\sigma>1)\nonumber
\end{eqnarray}
in which $a_1=1$, $a_n\ll n^{\epsilon}$ $(\epsilon>0)$, $1/f(s)$ is bounded when $\sigma\geq \sigma_0$ and $f$ extends to an analytic function on $\mathbb{C}$ except possibly at $s=1$. Also
\begin{eqnarray}\label{pointwise}
\Phi(s)f(s)=\Phi^*(1-s)f^*(1-s)\hspace{0.5cm}\nonumber
\end{eqnarray}
where $f^{\ast}(s)=\overline{f(\overline{s})}$ and
\begin{eqnarray}
\Phi(s)=wQ^s\prod_{j\leq J}\Gamma\left(\lambda_js+\mu_j\right)\nonumber
\end{eqnarray}
in which $|w|=1$, $Q>0$, $\lambda_j>0$ and $\Re\mu_j\geq 0$.
\end{hypothesis}

\noindent It is conjectured that such $f$ satisfy the Lindelof hypothesis (LH), which asserts that $b=1/2$. Equivalently,
\begin{eqnarray}
\sigma_{p}(1+p\alpha)=\frac{1}{2}-\frac{\alpha}{d}\hspace{1cm}(\alpha,p>0)\nonumber
\end{eqnarray}
or that $\sigma_p=1/2$ for all $p>0$, where
\begin{eqnarray}
\sigma_{p}=\lim_{\alpha\rightarrow 0}\sigma_p(\alpha).\nonumber
\end{eqnarray}
Despite that the precise values of the $\sigma_p$ are typically unknown when $p>0$ is fixed, Bombieri and Friedlander \cite{BF} introduce a mild zero-density hypothesis and demonstrate that general properties of $f$ can then be deduced by considering $p$ arbitrarily small. This is discussed in \S\ref{BF} below. In \S\ref{hyp} we consider a certain refinement, and in \S\ref{ent} a connection with the Lindel\"of hypothesis.

\subsection{The Bombieri-Friedlander zero-density hypothesis}\label{BF}
Bombieri and Freidlander  \cite{BF} show that the following hypothesis\footnote{More precisely, Hypothesis \ref{h2} is the Bombieri-Friedlaner hypothesis for both $f$ and $f^{*}$ because $N_{\pm}(\sigma,T)$ counts zeros bilaterally.} implies the sharp lower bound $\gg T^{d-o(1)}$ for the length of Dirichlet polynomial approximations to $f(s)$ pointwise when $|t|\in[T,2T]$ and $\sigma<1/2$ to within an error $\ll T^{-\delta}$.

\begin{hypothesis}\label{h2}Let $N_{\pm}(\sigma,T)$ denote the number of zeros of $f$ with imaginary part of absolute value at most $T$ and real part at least $\sigma$, and set
\begin{eqnarray}\label{bodef}
b_0&:=&\inf\{\sigma\leq 1:N_{\pm}(\sigma,T)=o(T\log T)\}.
\end{eqnarray}
Then $b_0=1/2$.
\end{hypothesis}

Hypothesis \ref{h2} may be regarded as LH ``on average'', since a trivial modification of the Backlund-Littlewood theorem (see \cite{Titch},  \S 13.5) shows that the abscissa $b$ defined in (\ref{bdef}) may also be defined as 
\begin{eqnarray}\label{bdef2}
b=\inf\{\sigma\leq 1:N_{\pm}(\sigma,T+1)-N_{\pm}(\sigma,T)=o(\log T)\}.\nonumber
\end{eqnarray}
Hypothesis \ref{h2} is milder than $\sigma_p=1/2$ for some fixed $p>0$, while it is arguable that the stronger zero-density estimate $N_{\pm}(\sigma,T)\ll T$ $(\sigma>1/2)$ is not because the proofs of the latter typically entail $\sigma_2=1/2$.

Since Hypothesis \ref{h3} gives
\begin{eqnarray}\label{feone}
|f(\sigma+it)|\asymp |t|^{d(1/2-\sigma)}|f(1-\sigma+it)|\hspace{0.5cm}\textrm{where}\hspace{0.5cm}d=2\sum_{j\leq J}\lambda_j,\nonumber
\end{eqnarray}
by Littlewood's lemma (Titchmarsh \cite{Titch}, \S 9.9, \S 9.15) and the fact that 
\begin{eqnarray}
N_{\pm}(T):=N_{\pm}(-1,T)\sim \frac{d}{\pi}T\log T,\nonumber
\end{eqnarray} 
Hypothesis \ref{h2} is in this case equivalent to
\begin{eqnarray}\label{importantproperty}
\lim_{T\rightarrow\infty}\frac{1}{2T\log T}\int_{-T}^{T}\log |f(\sigma+it)|dt
&=&\max\left(\frac{d}{2}-d\sigma,0\right).\nonumber
\end{eqnarray}
Also under Hypothesis \ref{h3}, this is equivalent to the qualitative estimate
\begin{eqnarray}\label{densitybf}
\textrm{meas}\left\{|t|\leq T: \frac{\log |f(\sigma+it)|}{\log T}>\max\left(\frac{d}{2}-d\sigma,0\right)+\epsilon\right\}&=&o_{\epsilon,\sigma}(T)\hspace{1cm}(\epsilon>0).\nonumber\\
\end{eqnarray}

\subsection{A hypothesis on the density of constellations of zeros}\label{hyp}
The third hypothesis is a power saving refinement of (\ref{densitybf}): 
\begin{hypothesis}\label{h1}Assume that the limits 
\begin{eqnarray}\label{meanass}
\ell(\sigma)&=&\lim_{T\rightarrow\infty}\frac{1}{2T\log T}\int_{-T}^{T}\log |f(\sigma+it)|dt\nonumber
\end{eqnarray}
exist. Then for every $\epsilon>0$ there is a $\delta>0$ such that
\begin{eqnarray}\label{density}
\emph{meas}\left\{|t|\leq T: \frac{\log |f(\sigma+it)|}{\log T}> \ell(\sigma)+\epsilon \right\}&\ll_{\epsilon,\sigma}& T^{1-\delta}.
\end{eqnarray}
\end{hypothesis}
\noindent 
Similarly to Hypothesis \ref{h2}, this is milder than having $\sigma_p=1/2$ for some fixed $p>0$ because the latter means we can take any $\delta<\epsilon p$ above. Hypothesis \ref{h1} has a more direct relationship with the weighted $L^p$ abscissae when $p$ is small and putative \emph{constellations} of zeros, i.e. $\Omega(\log T)$ zeros bounded away from the critical line having imaginary parts in $(t,t+1]$ or  $[-t-1,-t)$:

\begin{theorem}\label{t2}Assume hypotheses \ref{h3} and \ref{h2}. Then Hypothesis \ref{h1} is equivalent to each of the following:
\begin{enumerate}[(i)]

\item{For every fixed $\sigma>1/2$ and $\epsilon>0$ there is a $\delta>0$ such that
\begin{eqnarray}\label{constellations}
\emph{meas}\{t\in[0,T]:N_{\pm}(\sigma,t+1)-N_{\pm}(\sigma,t)>\epsilon \log T\}\ll_{\epsilon,\sigma} T^{1-\delta}.
\end{eqnarray}}

\item{For every fixed $\alpha>0$
\begin{eqnarray}\label{continuity}
\lim_{p\rightarrow 0}\sigma_{p}(1+p\alpha)=\frac{1}{2}-\frac{\alpha}{d}.
\end{eqnarray}}

\item{For every fixed $\epsilon>0$ there is a $\delta>0$ such that
\begin{eqnarray}\label{densitycrit}
\emph{meas}\left\{|t|\leq T: \frac{\log |f(1/2+it)|}{\log T}> \epsilon \right\}&\ll_{\epsilon}& T^{1-\delta}.\nonumber
\end{eqnarray}
}

\end{enumerate}
\end{theorem} 

Theorem \ref{t2} is proved in \S\ref{POT} using a weighted version of Littlewood's lemma due to Selberg.

\subsection{Entropy and the Lindel\"of hypothesis}\label{ent}
Hypothesis \ref{h1} is a critical refinement of the estimate (\ref*{densitybf}) in the sense that it is also sufficient to establish an entropic characterisation of LH in terms of the Gibbs measures:
\begin{definition}\label{gibdef}For measurable subsets $A\subseteq [-T,T]$,
\begin{eqnarray}
F_{\sigma,T,\beta}(A)=\frac{\int_{A}e^{-\beta X_{\sigma,T}(t)}dt}{\int_{-T}^Te^{-\beta X_{\sigma,T}(t)}dy}=\frac{\int_A|f(\sigma+it)|^{\beta}dt}{\int_{-T}^{T}|f(\sigma+iy)|^{\beta}dy}\nonumber
\end{eqnarray}
in which we may take the energy to be normalised as
\begin{eqnarray}\label{et}
X_{\sigma,T}(t)=\max_{|y|\leq T}\log |f(\sigma+iy)|-\log|f(\sigma+it)|\hspace{1cm}(-T\leq t\leq T).\nonumber
\end{eqnarray}
\end{definition}
\noindent Following the general reasoning of Fyodorov and Keating (see  \S3 in \cite{FK}, also Carpentier and Le Doussal \cite{CLD}), the Helmholtz free energy in the canonical ensemble for a classical system with $M$ states is 
\begin{eqnarray}
-\frac{\log Z_{\beta}}{\beta}=U_{\beta}-\frac{S_{\beta}}{\beta}\nonumber
\end{eqnarray}
in which $Z_{\beta}$ is the partition function, $U_{\beta}$ is the internal energy and $S_{\beta}$ is the Shannon entropy at inverse temperature $\beta$. That is,
\begin{eqnarray}
-\frac{1}{\beta}\log\left(\sum_{i=1}^Me^{-\beta X_i}\right)=\sum_{i=1}^M\frac{e^{-\beta X_i}}{\sum_{j=1}^Me^{-\beta X_j}}X_i+\frac{1}{\beta}\sum_{i=1}^M\frac{e^{-\beta X_i}}{\sum_{j=1}^Me^{-\beta X_j}}\log\left(\frac{e^{-\beta X_i}}{\sum_{j=1}^Me^{-\beta X_j}}\right)
\nonumber
\end{eqnarray}
in which $X_j$ is the energy of the $j$th state. Taking $X_j=X_{\sigma,T}(2jT/M-T)$ and 
adding
\begin{eqnarray}
\frac{1}{\beta}\log M=\frac{1}{\beta}\log Z_0=\frac{1}{\beta}\log S_0\nonumber
\end{eqnarray}
above to ensure convergence in the $M\rightarrow\infty$ limit gives
\begin{eqnarray}\label{rhso}
\mathcal{F}_{\beta}(\sigma,T)&=& U_{\beta}(\sigma,T) +\frac{1}{\beta}D_{\beta}(\sigma,T)\nonumber
\end{eqnarray}
where:

\begin{definition}\label{divdef}
\begin{enumerate}[(i)]
\item{The thermodynamic potential is
\begin{eqnarray}
\mathcal{F}_{\beta}(\sigma,T)  &=&-\frac{1}{\beta}\log \left(\frac{1}{2T}\int_{-T}^{T}e^{-\beta X_{\sigma,T}(t)}dt \right);\nonumber
\end{eqnarray}
}

\item{The internal energy is
\begin{eqnarray}
U_{\beta}(\sigma,T)&=& \int_{-T}^T\frac{e^{-\beta X_{\sigma,T}(t)}}{\int_{-T}^Te^{-\beta X_{\sigma,T}(y)}dy}X_{\sigma,T}(t)dt;\nonumber
\end{eqnarray}

}

\item{The relative entropy/Kullback-Leibler divergence of $F_{\sigma,T,\beta}$ with respect to the uniform measure on $[-T,T]$
is
\begin{eqnarray}\label{div1}
D_{\beta}(\sigma,T)&=&\int_{-T}^{T}\frac{e^{-\beta X_{\sigma,T}(t)}}{\int_{-T}^Te^{-\beta X_{\sigma,T}(y)}dy}\log\left(\frac{e^{-\beta X_{\sigma,T}(t)}}{\frac{1}{2T}\int_{-T}^Te^{-\beta X_{\sigma,T}(y)}dy}\right)dt.\nonumber
\end{eqnarray} 

}

\end{enumerate}
\end{definition}

Then the characterisation is as follows. 
\begin{theorem}\label{nicecor}Assume hypotheses  \ref{h3}, \ref{h2} and \ref{h1}. Then for every $1-b<\sigma< b$ there is a $\beta(\sigma)\geq 0$ such that 
\begin{eqnarray}\label{modulo}
D_{\beta}(\sigma,T)&=&\Omega\left(\log T\right)\hspace{1cm}(\beta>\beta(\sigma)).\nonumber
\end{eqnarray}
Otherwise, 
\begin{eqnarray}\label{otherwisebound}
D_{\beta}(\sigma,T)&=&o_{d,\sigma}(\beta\log T)\hspace{1cm}(\beta\geq 0).\nonumber
\end{eqnarray}
In particular, $D_{\beta}(\sigma,T)$ is non-decreasing in $\beta$.
\end{theorem}

The proof of Theorem \ref{nicecor} is given in \S\ref{POT}; the upper bound is a relatively trivial consequence of the general upper bound 
\begin{eqnarray}
D_{\beta}(\sigma,T)&\leq &\mu(\sigma)\beta\log T+o(\beta\log T)\nonumber
\end{eqnarray}
while the lower bound requires hypotheses \ref{h2} and \ref{h1} when $\sigma_p=1/2$ is not known for any fixed $p>0$.

\section{Preliminary lemmas}\label{PI}

\subsection{Level sets and the $L^p$ abscissae}\label{pre}

\begin{lemma}\label{th2}If $1<\alpha\leq \mu(a)p$ then
\begin{eqnarray}\label{moms}
\sigma_p(\alpha)=\inf\left\{\sigma< 1:\int_{-T}^T|f(\sigma+it)|^pdt \ll T^{\alpha}\right\}.
\end{eqnarray}
Moreover,
\begin{eqnarray}\label{momsd}
\sigma_p(\alpha)=\inf\left\{\sigma< 1:\left(\int_{-2T}^{-T}+\int_{T}^{2T}\right)|f(\sigma+it)|^pdt \ll T^{\alpha}\right\}.
\end{eqnarray} 
\end{lemma}

\begin{proof}
Equation (\ref{moms}) is a consequence of the convexity theorem of Hardy, Ingham and P\'olya (\cite{HIP}, Theorem 6) that, if $f(z)$ is analytic in $\rho\leq x\leq\tau$, $\sigma=\phi\rho+(1-\phi)\tau$ $(0< \phi< 1)$
\begin{eqnarray}
\int_{-T}^T |f(\rho+iy)|^{p}dy\ll T^{\nu}\hspace{0.5cm}\textrm{and}\hspace{0.5cm}\int_{-T}^T |f(\tau+iy)|^{p}dy\ll T^{\xi}\hspace{0.5cm}(p,\nu,\xi>0),\nonumber
\end{eqnarray}
then
\begin{eqnarray}\label{Hip}
\int_{-T}^T |f(\sigma+it)|^{p}dt\ll T^{\nu\phi +\xi(1-\phi)}.
\end{eqnarray}
To see this, take
\begin{eqnarray}\label{range}
\rho=\inf\left\{x< 1:\int_{-T}^T|f(x+iy)|^{p}dy \ll T^{\alpha}\right\}+\epsilon\nonumber
\end{eqnarray}
and $\tau=1-\epsilon$ so (\ref{Hip}) gives
\begin{eqnarray}\label{nbound}
\int_{-T}^T |f(\sigma+it)|^{p}dt &\ll& T^{\alpha\phi+(1+p(\mu(1-\epsilon)+\epsilon))(1-\phi)}\nonumber\\
&=&T^{\alpha+(1-\alpha)(1-\phi)+p(\mu(1-\epsilon)+\epsilon)(1-\phi)}\hspace{1cm}(\rho<\sigma<\tau)\nonumber
\end{eqnarray}
in which the exponent of $T$ is strictly less than $\alpha$ when $\alpha>1$ and $\epsilon$ is small enough. Integrating by parts, $\|f_{\sigma}\|_{c,p,\alpha}<\infty$ for such $\sigma$. Conversely, if $\sigma_p(\alpha)<\sigma<1$ and $1<\alpha\leq \mu(a)p$ then
\begin{eqnarray}\label{one}
\int_{-T}^T|f(\sigma+it)|^pdt \leq  |c+iT|^{\alpha}\|f_{\sigma}\|^p_{c,p,\alpha}\ll T^{\alpha}.\nonumber
\end{eqnarray}

Lastly, the condition in (\ref{momsd}) implies the condition in (\ref{moms}) by summing over dyadic intervals and otherwise 
\begin{eqnarray}
\limsup_{T\rightarrow\infty}T^{-\alpha}\left(\int_{-2T}^{-T}+\int_{T}^{2T}\right)|f(\sigma+it)|^pdt\nonumber
\end{eqnarray}
is infinite so then the condition in (\ref{moms}) also fails. 
\end{proof}

Consequently, for each fixed $p>0$ set
\begin{eqnarray}\label{alt}
\mu_{p}(\sigma)=\limsup_{T\rightarrow\infty}\frac{\log\left(\frac{1}{2T}\int_{-T}^T|f(\sigma+it)|^pdt \right)}{\log T} 
\end{eqnarray}
(see also Titchmarsh \cite{Titch}, \S 7.8). Then $\sigma_{p}(1+\alpha)$ is the inverse of the map $\sigma\mapsto \mu_{p}(\sigma)$ on the domain $a\leq \sigma < \sigma_p$, i.e.
\begin{eqnarray}\label{inverses}
\sigma_{p}(1+\alpha)=\left\{a\leq \sigma< \sigma_p: \mu_{p}(\sigma)=\alpha\right\}.
\end{eqnarray}
The theorem of Hardy, Ingham and P\'olya quoted above shows that $\mu_{p}(\sigma)$ is convex and strictly decreasing on this domain therefore $\sigma_{p}(1+\alpha)$ is convex and strictly decreasing on the domain $\alpha>1$. However $\mu_{p}(\sigma)=0$ is not invertible if $\sigma_p\leq \sigma< 1$.

For $T,V>0$ set
\begin{eqnarray}
M(\sigma,T,V)=\textrm{meas}\left\{|t|\leq T: |f(\sigma+it)|>V \right\}\nonumber
\end{eqnarray}
so that 
\begin{eqnarray}\label{layers}
\int_{-T}^T |f(\sigma+it)|^{p}dt=p\int_{0}^{\max_{|y|\leq T}|f(\sigma+iy)|}M(\sigma,T,V)V^{p-1}dV\hspace{0.5cm}(p>0)
\end{eqnarray}
and
\begin{eqnarray}
M(\sigma,T,T^v)=\textrm{meas}\left\{|t|\leq T: \frac{\log|f(\sigma+it)|}{\log T}>v \right\}\hspace{1cm}(T>1,v>0)\nonumber
\end{eqnarray}
are the measures of the level sets we are interested in. The next lemma expresses these measures in terms of the $L^p$ abscissae.

\begin{lemma}\label{lsl}For $\alpha>1$ and $p>0$,
\begin{eqnarray}\label{levelset}
\sigma_{p}(\alpha)=\min\{\sigma<b:M(\sigma,T,T^v)\ll_{p,\epsilon,\sigma}T^{\alpha-vp+\epsilon}\hspace{0.2cm}(\epsilon>0), \emph{ uniformly in $v\geq (\alpha-1)/p$}\}\nonumber\\
\end{eqnarray}
and
\begin{eqnarray}\label{layer}
\mu_{p}(\sigma)=\min\{w\geq 0:M(\sigma,T,V)\ll_{p,\epsilon,\sigma}T^{1+w+\epsilon}V^{-p}\hspace{0.2cm}(\epsilon>0), \emph{ uniformly in $V\geq T^{w/p}$}\}.\nonumber\\
\end{eqnarray}
\end{lemma}
\begin{proof}If $\mu_{p}(\sigma)\leq w$ then Markov's inequality and (\ref{alt}) gives 
\begin{eqnarray}\label{markov}
M(\sigma,T,V)\ll_{\epsilon}T^{1+w+\epsilon}V^{-p}\hspace{1cm}(V\geq 1).
\end{eqnarray}
Conversely, by (\ref{layers}) and the polynomial bound $\max_{|y|\leq T}|f(\sigma+iy)|\leq T^C$, assuming (\ref{markov}) gives 
\begin{eqnarray}\label{layer2}
\int_{-T}^T |f(\sigma+it)|^{p}dt &\leq &2T+p\int_1^{T^C}M(\sigma,T,V)V^{p-1}dV\nonumber\\
&\ll_{\epsilon}& T^{1+w+\epsilon}\log T\nonumber
\end{eqnarray}
so taking logarithms, dividing by $\log T$ and making $\epsilon\rightarrow 0$ gives $\mu_{p}(\sigma)\leq w$. Thus (\ref{markov}) and $\mu_{p}(\sigma)\leq w$ are equivalent, and (\ref{markov}) is trivial when $V<T^{w/p}$. This gives (\ref{layer}). Lastly, convexity of $\sigma_{p}(\alpha)$ in $\alpha$ given by the inverse relation (\ref{inverses}) gives (\ref{levelset}).
\end{proof}

We can now prove the following. 
\begin{lemma}\label{th3}
For $\sigma<b$ there exists $0<\gamma<\mu(\sigma)$ and $\delta>0$ such that 
\begin{eqnarray}\label{V2}
\emph{meas}\left\{|t|\leq T: \frac{\log |f(\sigma+it)|}{\log T}> \mu(\sigma)-\gamma \right\}&\ll& T^{1-\delta}
\end{eqnarray}
if and only if $\mu_{p}(\sigma)<p\mu(\sigma)$ for some fixed $p>0$. In particular,
\begin{eqnarray}\label{admissibles}
0<\gamma<\mu(\sigma)-\frac{\mu_{p}(\sigma)}{p}\hspace{0.4cm}\textrm{and}\hspace{0.4cm}\delta<p\mu(\sigma)-\mu_{p}(\sigma)-p\gamma
\end{eqnarray}
are admissible. Otherwise $\mu_{p}(\sigma)=p\mu(\sigma)$ for all $p>0$. 
\end{lemma}

\subsubsection*{Remark} Hypothesis \ref{h1} is therefore equivalent to the truth of the following:
\begin{enumerate}[(i)]
\item{If $\mu_{p}(\sigma)<p\mu(\sigma)$ then for every $\epsilon>0$ we may choose $p>0$ such that $\mu_{p}(\sigma)/p<\ell(\sigma)+\epsilon$. In other words, $\mu_{p}(\sigma)/p\rightarrow \ell(\sigma)$ as $p\rightarrow 0$.}

\item{If $\mu_{p}(\sigma)=p\mu(\sigma)$ then $\ell(\sigma)=\mu(\sigma)$. }
\end{enumerate}

\begin{proof}
If the condition holds put $w=\mu_{p}(\sigma)$
and $V=T^{\mu(\sigma)-\gamma}$ in (\ref{layer}) which gives (\ref{admissibles}). 

Conversely, (\ref{V2}) says that
\begin{eqnarray}
M(\sigma,T,T^{\mu(\sigma)-\gamma})\ll  T^{1-\delta}\nonumber
\end{eqnarray}
so if 
\begin{eqnarray}\label{split}
\{t\in\mathbb{R}: |t|\leq T\}=E_1(\sigma,T,\gamma)\cup E_2(\sigma,T,\gamma)\nonumber
\end{eqnarray}
where
\begin{eqnarray}
|f(\sigma+it)|\leq T^{\mu(\sigma)-\gamma}\hspace{0.2cm}(t\in E_1(\sigma,T,\gamma))\hspace{0.4cm}\textrm{or}\hspace{0.4cm}|f(\sigma+it)|> T^{\mu(\sigma)-\gamma}\hspace{0.2cm}(t\in E_2(\sigma,T,\gamma))\nonumber
\end{eqnarray}
then
\begin{eqnarray}
\int_{E_1(\sigma,T,\gamma)}|f(\sigma+it)|^{p}dt\ll T^{1+p(\mu(\sigma)-\gamma)}\hspace{0.4cm}\textrm{and}\hspace{0.4cm}\int_{E_2(\sigma,T,\gamma)}|f(\sigma+it)|^{p}dt\ll T^{1+p\mu(\sigma)-\delta+\epsilon}\nonumber
\end{eqnarray}
so
\begin{eqnarray}
\int^{T}_{-T}|f(\sigma+it)|^{p}dt\ll T^{1+p\mu(\sigma)-\min(p\gamma,\delta)+\epsilon}\nonumber
\end{eqnarray}
which gives $\mu_{p}(\sigma)\leq p\mu(\sigma)-\min(p\gamma,\delta)<p\mu(\sigma)$. 

Otherwise $\mu_{p}(\sigma)=p\mu(\sigma)$ for all $p>0$ because (\ref{V2}) does not depend on $p$.
\end{proof}

\subsection{Thermodynamic potential and Hypothesis \ref{h1}}\label{largevalues} 

Lemma \ref{th3} says that there are power savings in polynomially large value density if $\mu(\sigma)>\mu_{\beta}(\sigma)/\beta$. We now set 
\begin{eqnarray}\label{pden}
\|f_{\sigma,T}\|_{\beta}=\left(\frac{1}{2T}\int_{-T}^{T}|f(\sigma+it)|^{\beta}dt \right)^{1/{\beta}}\hspace{1cm}(\beta>0)\nonumber
\end{eqnarray}
so that
\begin{eqnarray}
\mathcal{F}_{\beta}(\sigma,T)&=&\log \|f_{\sigma,T}\|_{\infty}-\log \|f_{\sigma,T}\|_{\beta}\nonumber
\end{eqnarray}
is the thermodynamic potential in Definition \ref{divdef}, and\footnote{$\mathcal{F}_{\beta}(\sigma)$ is analogous to the mean normalised free energy introduced by Fyodorov and Keating in \S 2.5 of \cite{FK} but here the normalisation is $\log T$ rather than $\log\log T$. This normalisation makes $\mathcal{F}_{\beta}(\sigma)$ finite and non-negative unconditionally, and non-zero precisely when $1-b<\sigma<b$.}

\begin{eqnarray}\label{DTdef}
\mathcal{F}_{\beta}(\sigma)&=&\liminf_{T\rightarrow \infty}\frac{\mathcal{F}_{\beta}(\sigma,T)}{\log T}\nonumber\\
&=&\lim_{T\rightarrow\infty}\frac{\log \|f_{\sigma,T}\|_{\infty}}{\log T}-\limsup_{T\rightarrow\infty}\frac{\log \|f_{\sigma,T}\|_{\beta}}{\log T}\nonumber\\
&=& \mu(\sigma)-\frac{\mu_{\beta}(\sigma)}{\beta}\hspace{1cm}(\beta>0).\nonumber
\end{eqnarray}
\noindent The next lemma provides the interpretation of $\mathcal{F}_{\beta}(\sigma)$ in terms of the Gibbs measures, which will also allow us to determine $\mathcal{F}_{0}(\sigma)$. 
\begin{lemma}[The potential as an integral of relative entropy]\label{le} 
For $T>1$ and $\beta\geq 0$,
\begin{eqnarray}\label{pintegral}
\mathcal{F}_{\beta}(\sigma,T)=\int_{\beta}^{\infty}D_{\alpha}(\sigma,T)\frac{d\alpha}{\alpha^2}
\end{eqnarray}
and an upper bound is
\begin{eqnarray}\label{upperbound}
D_{\beta}(\sigma,T)&\leq& \beta\mu(\sigma)\log T+o(\beta\log T).
\end{eqnarray}

\end{lemma}

\begin{proof}
Note that 
\begin{eqnarray}\label{derivative}
\frac{d}{d\beta}\log\|f_{\sigma,T}\|_{\beta}\geq 0\nonumber
\end{eqnarray}
by H\"older. This equals
\begin{eqnarray}\label{calcabove}
&&\frac{1}{\beta}\frac{\frac{d}{d\beta}\int_{-T}^{T}|f(\sigma+it)|^{\beta}dt}{\int_{-T}^{T}|f(\sigma+iy)|^{\beta}dy}-\frac{1}{\beta^2}\log\left(\frac{1}{2T}\int_{-T}^{T}|f(\sigma+iy)|^{\beta}dy \right)
\nonumber\\
&=&\frac{1}{\beta^2}\frac{\int_{-T}^{T}|f(\sigma+it)|^{\beta}\log|f(\sigma+it)|^{\beta}dt}{\int_{-T}^{T}|f(\sigma+iy)|^{\beta}dy}-\frac{1}{\beta^2}\log\left(\frac{1}{2T}\int_{-T}^{T}|f(\sigma+iy)|^{\beta}dy \right)\nonumber\\
&=&\frac{1}{{\beta}^2}\int_{-T}^{T}\frac{|f(\sigma+it)|^{\beta}}{\int_{-T}^{T}|f(\sigma+iy)|^{\beta}dy}\log\left(\frac{|f(\sigma+it)|^{\beta}}{\frac{1}{2T}\int_{-T}^{T}|f(\sigma+iy)|^{\beta}dy}\right)dt\nonumber\\
\end{eqnarray}
and integrating gives (\ref{pintegral}). 

Now taking  $\sigma=\sigma_0$ and $\tau=\sigma_0+1$ in Ingham's analogue of Gabriel's convexity theorem (\ref{ing}) and using the initial assumption (\ref{c}), it is immediate that
\begin{eqnarray}\label{inghams2}
\int_{-T}^T |f(\rho+iy)|^{\beta}dy\gg T\hspace{1cm}(\rho\leq 1)\nonumber
\end{eqnarray}
so the second term in the second line of (\ref{calcabove}) above is $\ll 1/\beta^{2}$ and the first term is trivially $\leq\mu(\sigma)\log T/\beta+o(\log T/\beta)$. This gives (\ref{upperbound}).
\end{proof}

In particular,
\begin{eqnarray}\label{logi}
\frac{\mathcal{F}_0(\sigma,T)}{\log T}
&=& \frac{\max_{|t|\leq T}\log |f(\sigma+it)|}{\log T}-\frac{1}{2T\log T}\int_{-T}^{T}\log |f(\sigma+it)|dt\nonumber
\end{eqnarray}
so if
\begin{eqnarray}\label{meanasso}
\ell(\sigma)&=&\lim_{T\rightarrow\infty}\frac{1}{2T\log T}\int_{-T}^{T}\log |f(\sigma+it)|dt\nonumber
\end{eqnarray}
exists we have
\begin{eqnarray}\label{nicequant}
\mathcal{F}_0(\sigma)&=&\mu(\sigma)-\ell(\sigma).\nonumber
\end{eqnarray}
In general $\mathcal{F}_{\beta}(\sigma)$ is continuous in ${\beta}>0$ because $\mu_{\beta}(\sigma)$ is convex, therefore ${\beta}\mathcal{F}_{\beta}(\sigma)={\beta}\mu(\sigma)-\mu_{\beta}(\sigma)$ is concave so
\begin{eqnarray}\label{obvious}
0\leq  \mathcal{F}_{1/{\beta}}(\sigma)\leq \mathcal{F}_0(\sigma)\nonumber
\end{eqnarray}
 is concave and non-decreasing in ${\beta}>0$. The next lemma simply confirms that $\mathcal{F}_{\beta}(\sigma)$ is continuous at ${\beta}=0$ under Hypothesis \ref{h1}, and thus $\mathcal{F}_{\beta}(\sigma)=0$ for some $\sigma<b$ implies that $\mu(\sigma)=\ell(\sigma)$, in which case polynomially large value density is essentially as large as possible. That is to say, 
\begin{eqnarray}\label{measure2}
\textrm{meas}\left\{|t|\leq T:\frac{\log |f(\sigma+it)|}{\log T}>\mu(\sigma)-\epsilon\right\}\sim 2T\hspace{1cm}(\epsilon>0).\nonumber\\
\end{eqnarray}
In turn, this implies that zero-density is essentially as large as possible, that is
\begin{eqnarray}\label{zd}
N_{\pm}\left(\sigma-\delta,T\right)=\Omega (T\log T)\hspace{1cm}(\delta>0)
\end{eqnarray}
so $\sigma\leq b_0$ where $b_0$ is defined in (\ref{bodef}), by a well-known result of Littlewood, as follows.

\begin{lemma}\label{maintheorem} Assume Hypothesis \ref{h1}. Then $\mathcal{F}_{\beta}(\sigma)$ is continuous at ${\beta}=0$. Also, if $\mathcal{F}_{\beta}(\sigma)=0$ for some $\sigma<b$ then $\sigma\leq b_0$.
\end{lemma}

\begin{proof}
We have
\begin{eqnarray}
\mathcal{F}_{0}(\sigma)-\mathcal{F}_{\beta}(\sigma)&=&\mathcal{F}_{0}(\sigma)-\liminf_{T\rightarrow \infty}\frac{\mathcal{F}_{\beta}(\sigma,T)}{\log T}\nonumber\\
&=&\limsup_{T\rightarrow \infty}\frac{\log \|f_{\sigma,T}\|_{\beta}}{\log T}-\ell(\sigma)\nonumber
\end{eqnarray}
which is $o(1)$ as $\beta\rightarrow 0$.

That $\mathcal{F}_{\beta}(\sigma)=0$ for some $\sigma<b$ implies $\sigma\leq b_0$ follows from a result of Littlewood (see Titchmarsh \cite{Titch}, Theorem 13.5), which translates into our context as follows.
\begin{lemma}[Littlewood]\label{ll}
Let $\gamma,\delta>0$ and $|t|>r_0$ $(0<r_0<\sigma_0-a)$. If the number of zeros of $f$ in the disc of radius $r_0$ centred at $\sigma_0+it$ is  $<\gamma \log |t|$ then 
\begin{eqnarray}
\log|f(\sigma_0-r_0+\delta+it)|\ll_{\delta}\gamma \log |t|.\nonumber
\end{eqnarray}
\end{lemma}
\noindent 
Indeed, taking $r_0=\sigma_0-\sigma+\delta$ in Lemma \ref{ll}, (\ref{measure2}) implies (\ref{zd}).
\end{proof}

\subsection{Implications of Hypothesis \ref{h3}}\label{FEZ}
The functional equation gives
\begin{eqnarray}\label{fem}
\mu(\sigma)=\mu(1-\sigma)+d\left(\frac{1}{2}-\sigma\right)\hspace{0.5cm}\textrm{and}\hspace{0.5cm}\mu_{\beta}(\sigma)=\mu_{\beta}(1-\sigma)+d{\beta}\left(\frac{1}{2}-\sigma\right)\nonumber
\end{eqnarray}
therefore
\begin{eqnarray}\label{feh}
\mathcal{F}_{\beta}(\sigma)=\mathcal{F}_{\beta}(1-\sigma)
\end{eqnarray}
and in particular
\begin{eqnarray}\label{keyprop}
\mathcal{F}_{\beta}(\sigma)=0\hspace{0.5cm}\left(\sigma \leq 1-b, \sigma\geq b\right).
\end{eqnarray}
On Hypothesis \ref{h2}
\begin{eqnarray}\label{datum}
\mathcal{F}_0(\sigma)=\mu(\sigma)-\ell(\sigma)= \left\{
                \begin{array}{ll}
                  \mu(1-\sigma)\hspace{1cm} (\sigma\leq 1/2)  \\
               \mu(\sigma) \hspace{1.72cm}(\sigma\geq 1/2)
                \end{array}
              \right.
\end{eqnarray}
so $\mathcal{F}_0(\sigma)>0$ if and only if $1-b<\sigma<b$. The converse to (\ref{keyprop}) also follows immediately from Lemma \ref{maintheorem} in this case:

\begin{lemma}\label{nicethm} Assume hypotheses \ref{h3}, \ref{h2} and \ref{h1}. Then $\mathcal{F}_{\beta}(\sigma)>0$ if and only if $1-b<\sigma<b$. In particular, 
\begin{eqnarray}\label{abovelims}
\lim_{{\beta}\rightarrow 0}\mathcal{F}_{\beta}(\sigma)=\left\{
                \begin{array}{ll}
                  \mu(1-\sigma)\hspace{1cm} (\sigma\leq 1/2)  \\
               \mu(\sigma) \hspace{1.72cm}(\sigma\geq 1/2).
                \end{array}
              \right.\nonumber
\end{eqnarray}
\end{lemma}
\begin{proof}
Hypothesis \ref{h2} gives $b_0=1/2$. Now suppose that $\mathcal{F}_{\beta}(\sigma)=0$. Then Hypothesis \ref{h1} and Lemma \ref{maintheorem} give $\sigma\leq b_0=1/2$, hence $\sigma\leq 1-b$ by Hypothesis \ref{h3} and (\ref{datum}). The conclusion now follows from (\ref{feh}).
\end{proof}

\section{Proofs of the theorems}\label{POT}

\begin{proof}[Proof of Theorem \ref{t2}] That hypotheses \ref{h3}---\ref{h2} and (\ref{constellations}) together imply Hypothesis \ref{h1} follows trivially from Lemma \ref{ll} in \S\ref{largevalues}. For the converse, we need a version of the argument principle due to Selberg \cite{S}. Conrey and Soundararajan (Lemma 2.1, \cite{CS}) state this as follows. Suppose that $f$ is holomorphic and has no zeros in
$\Re s \geq W$, $W_0<W<W_1$, $H>0$ and set
\begin{eqnarray}
B=\{s:W_0\leq\Re s\leq W_1,\ |\Im s|\leq H\}.\nonumber
\end{eqnarray}
Then, counting zeros with multiplicity,

\begin{eqnarray}\label{CS}
4H\sum_{\substack{\rho=\beta+i\gamma\in B\\ f(\rho)=0}}&&\cos\left(\frac{\pi\gamma}{2H}\right)\sinh\left(\pi\frac{\beta-W_0}{2H}\right)
\nonumber\\
&=&
\int_{-H}^{H}\cos\left(\frac{\pi u}{2H}\right)\log|f(W_0+iu)|du
\nonumber\\
&+&
\int_{W_0}^{W_1}\sinh\left(\pi\frac{w-W_0}{2H}\right)\log|f(w+iH)f(w-iH)|dw
\nonumber\\
&-&
\Re\int_{-H}^{H}\cos\left(\pi\frac{W_1-W_0+iu}{2iH}\right)\log f(W_1+iu)du.
\end{eqnarray}

To proceed, assume hypotheses \ref{h3}---\ref{h1} and centre (\ref{CS}) on $\pm t\pm 1/2$ with $H+2<t\leq T$. Take $W_0=1/2$, $W=2$ and use that $f$ is polynomially bounded on the horizontal segments and $1/f$ is bounded when $\sigma\geq 2$. This gives 
\begin{eqnarray}\label{CS2}
4H\sum_{\substack{1/2< \beta< 2 \\ |\gamma\mp t\mp 1/2|\leq H}} &&\cos\left(\pi\frac{\gamma\mp t\mp 1/2}{2H}\right)\sinh\left(\pi\frac{\beta-1/2}{2H}\right)
\nonumber\\&\ll &
\int_{\pm t\pm 1/2-H}^{\pm t\pm 1/2+H}\cos\left(\pi \frac{u\mp t\mp 1/2}{2H}\right)\log\left|f\left(\frac{1}{2}+iu\right)\right|du
\nonumber\\
&+&\frac{\log T}{H}+H
\end{eqnarray}
in which we are summing/integrating over both intervals indicated by $\pm$ and the implied constant depends only on $f$. 

Now set
\begin{eqnarray}\label{indicated}
B_{\kappa}(\sigma, T)&=&\{t\in[0,T]:N_{\pm}(\sigma,t+1)-N_{\pm}(\sigma,t)>\kappa \log T\}\hspace{1cm}(\sigma>1/2,\kappa>0)\nonumber
\end{eqnarray}
so if $t\in B_{\kappa}(\sigma,T)$ then the left hand side of (\ref{CS2}) is $\gg_{\sigma,\kappa} \log T$, independently of $H$. Also set
\begin{eqnarray}\label{large}
E_{\epsilon}(T)&=&\left\{|t|\leq T+H+1:\frac{\log|f(1/2+it)|}{\log T}>\epsilon\right\}\hspace{1cm}(\epsilon>0)\nonumber
\end{eqnarray}
so the right hand side of (\ref{CS2}) gives
\begin{eqnarray}\label{clever}
\log T&\ll_{\sigma,\kappa}& \log T\int_{\pm t\pm 1/2-H}^{\pm t\pm 1/2+H}{\bf{1}} _{E_{\epsilon}(T)}(u)du+H\epsilon+\frac{\log T}{H} +H
\end{eqnarray}
First choosing $H$ sufficiently large and then $\epsilon$ sufficiently small, (\ref{clever}) gives
\begin{eqnarray}\label{mainbound}
1\ll_{\sigma,\kappa}\int_{\pm t\pm 1/2-H}^{\pm t\pm 1/2+H}{\bf{1}} _{E_{\epsilon}(T)}(u)du,\hspace{1cm}t\in B_{\kappa}(\sigma,T)\nonumber
\end{eqnarray}
so
\begin{eqnarray}\label{nicebound}
|B_{\kappa}(\sigma,T)|\ll_{\sigma,\kappa}|E_{\epsilon}(T)|\nonumber
\end{eqnarray}
and $|E_{\epsilon}(T)|\ll_{\epsilon,\sigma} T^{1-\delta}$ for every fixed $\epsilon>0$ on putting $\ell(1/2)=0$ in (\ref{density}).

For the second part, since $\sigma_{p}(1+p\alpha)$ is the inverse of $\mu_{p}(\sigma)/p$ when $\alpha>0$, (\ref{continuity}) is equivalent to $\ell(\sigma)=\lim_{p\rightarrow 0}\mu_{p}(\sigma)/p$ which is Hypothesis \ref{h1}.
\end{proof}

\begin{proof}[Proof of Theorem \ref{nicecor}]
By Lemma \ref{le},
\begin{eqnarray}\label{trickymeas}
\mathcal{F}_{1/\gamma}(\sigma)&=&\liminf_{T\rightarrow\infty}\int_{1/\gamma}^{\infty}\frac{D_{\beta}(\sigma,T)}{\log T}\frac{d\beta}{\beta^2}\nonumber\\
&=&\liminf_{T\rightarrow\infty}\int_{0}^{\gamma}\frac{D_{1/\beta}(\sigma,T)}{\log T}d\beta
\end{eqnarray}
in which the integrand is $\ll_{\sigma} 1/\beta$. Since $\mathcal{F}_{1/\gamma}(\sigma)$ is a concave function of $\gamma$, if $1-b<\sigma<b$ then (\ref{trickymeas}) is strictly increasing when $\gamma$ is sufficiently small by Lemma \ref{nicethm}. For $\alpha>0$ suppose that the subset of those $\alpha<\beta<\gamma$ for which $D_{1/\beta}(\sigma,T)=\Omega(\log T)$ has measure zero. Then the right hand side of (\ref{trickymeas}) is equal to 
\begin{eqnarray}\label{trickymeas2}
\liminf_{T\rightarrow\infty}\left(\int_{0}^{\alpha}\frac{D_{1/\beta}(\sigma,T)}{\log T}d\beta+o(1)\right)=\mathcal{F}_{1/\alpha}(\sigma),\nonumber
\end{eqnarray}
contrary to the fact that $\mathcal{F}_{1/\gamma}(\sigma)$ is strictly increasing. Therefore there is a $\beta(\sigma)\geq 0$ such that $D_{\beta}(\sigma,T)=\Omega(\log T)$ for $\beta$ in a set of positive measure in every nonempty open interval of $\mathbb{R}_{\geq\beta(\sigma)}$. This implies the same for every $\beta>\beta(\sigma)$ because (\ref{calcabove}) gives
\begin{eqnarray}
\frac{d}{d\beta}D_{\beta}(\sigma,T)&=&\beta\int_{-T}^T\frac{|f(\sigma+it)|^{\beta}}{\int_{-T}^{T}|f(\sigma+iy)|^{\beta}dy}\nonumber\\
&\times&\left(\log|f(\sigma+it)|-\frac{1}{2T}\int_{-T}^{T}\frac{|f(\sigma+ix)|^{\beta}}{\int_{-T}^{T}|f(\sigma+iy)|^{\beta}dy}\log|f(\sigma+ix)|dx\right)^2 dt\nonumber\\
&\geq& 0.\nonumber
\end{eqnarray}

When $\sigma\geq b$ the upper bound follows from Lemma \ref{le}, thus it remains to establish the upper bound when $\sigma<1/2$ if $b=1/2$ or when $\sigma\leq 1-b$ if $b>1/2$. In either case $\sigma<b$ so we can appeal to Lemma \ref{maintheorem}, specifically (\ref{measure2}), which ensures that 
\begin{eqnarray}
\frac{1}{2T}\int_{-T}^{T}|f(\sigma+iy)|^{\beta}dy&\gg& T^{\beta\mu(\sigma)-\beta\epsilon}\hspace{1cm}(T>T(\epsilon)). \nonumber
\end{eqnarray}
Therefore 
\begin{eqnarray}
-\log\left(\frac{1}{2T}\int_{-T}^{T}|f(\sigma+iy)|^{\beta}dy\right)\leq -\beta\mu(\sigma)\log T+o(\beta\log T)\nonumber
\end{eqnarray}
which gives
\begin{eqnarray}\label{modulo2}
D_{\beta}(\sigma,T)&\leq&\beta\int_{-T}^{T}\frac{|f(\sigma+it)|^{\beta}}{\int_{-T}^{T}|f(\sigma+iy)|^{\beta}dy}\log|f(\sigma+it)|dt-\beta\mu(\sigma)\log T+o(\beta\log T)\nonumber\\
&=&o(\beta\log T).\nonumber
\end{eqnarray}
\end{proof}

\section{Proof of Corollary \ref{th1}}\label{gabs} 
Take
\begin{eqnarray}\label{ratio}
h(z)=\left(\frac{\alpha\delta}{2c}\right) ^{\alpha L(z )}\frac{\Gamma\left(\frac{1+\alpha(\delta-L(z))}{2}\right)}{\Gamma\left(\frac{1+\alpha(\delta+L(z))}{2}\right)}\nonumber
\end{eqnarray}
with
\begin{eqnarray}
\delta=c\frac{|q-r|}{\tau-\rho}\hspace{1cm}\left(c>\frac{\tau-\rho}{1-\frac{\min(q,r)}{\max(q,r)}}\right)\nonumber
\end{eqnarray}
so $\delta>\max(q,r)$. By (\ref{linear}),
\begin{eqnarray}
\frac{1+\alpha(\delta-L(x))}{2}\geq \frac{1+\alpha(\delta-\max(q,r))}{2}>\frac{1}{2}\hspace{1cm}(\alpha>0,  \rho\leq x\leq \tau)\nonumber
\end{eqnarray}
so $h(z)$ is analytic in the strip. On the line $z=\sigma+iy$,
\begin{eqnarray}
L(z)=p+i\frac{r-q}{\tau-\rho}y\nonumber
\end{eqnarray}
then
\begin{eqnarray}\label{ratiomod}
\left(\frac{\alpha\delta}{2c}\right) ^{-\alpha p}|h(\sigma+iy)|=\left|\frac{\Gamma\left(\frac{1}{2}+\left(\frac{\alpha\delta}{2}-i\frac{r-q}{\tau-\rho}\frac{\alpha y}{2}\right)-\frac{\alpha p}{2}\right)}{\Gamma\left(\frac{1}{2}+\left(\frac{\alpha\delta}{2}-i\frac{r-q}{\tau-\rho}\frac{\alpha y}{2}\right)+\frac{\alpha p}{2}\right)}\right|\nonumber
\end{eqnarray}
so
\begin{eqnarray}\label{ratiomod2}
\left|c+iy\right|^{\alpha p}|h(\sigma+iy)|=\left|\frac{\Gamma\left(\frac{1}{2}+\left(\frac{\alpha\delta}{2}-i\frac{r-q}{\tau-\rho}\frac{\alpha y}{2}\right)-\frac{\alpha p}{2}\right)\left(\frac{\alpha\delta}{2}-i\frac{r-q}{\tau-\rho}\frac{\alpha y}{2}\right)^{\alpha p}}{\Gamma\left(\frac{1}{2}+\left(\frac{\alpha\delta}{2}-i\frac{r-q}{\tau-\rho}\frac{\alpha y}{2}\right)+\frac{\alpha p}{2}\right)}\right|.\nonumber\\
\end{eqnarray}

We set 
\begin{eqnarray}
\frac{u}{\alpha}=\frac{\delta}{2}-i\frac{r-q}{\tau-\rho}\frac{y}{2},\hspace{1cm}\frac{v}{\alpha}=\frac{p}{2}\nonumber
\end{eqnarray}
and use the classical formula
\begin{eqnarray}\label{binet}
\log\left|\frac{\Gamma\left(\frac{1}{2}+u-v\right)u^{2v}}{\Gamma\left(\frac{1}{2}+u+v\right)}\right|=\int_{0}^{\infty}\frac{e^{-t\Re u}}{t}\cos\left(t\Im u\right)\left(\frac{\sinh(tv)}{\sinh(t/2)}-2v\right)dt\nonumber
\end{eqnarray}
of Binet. This integral is absolutely convergent because 
\begin{eqnarray}
\Re u-v+\frac{1}{2}=\frac{1+\alpha(\delta-p)}{2}>\frac{1}{2}\hspace{1cm}(\delta>p).\nonumber
\end{eqnarray}
Since $\sinh(2v(t/2))/(t/2)$ is increasing in $t\geq 0$ we have
\begin{eqnarray}
\frac{\sinh(2v(t/2))}{2v(t/2)}\leq\frac{\sinh(t/2)}{(t/2)}\hspace{1cm}\left(0<v\leq \frac{1}{2}\right)\nonumber
\end{eqnarray}
so
\begin{eqnarray}
\frac{\sinh(vt)}{\sinh(t/2)}-2v\leq 0\hspace{0.5cm}\left(0<v\leq \frac{1}{2}\right)\hspace{0.5cm}\textrm{and}\hspace{0.5cm}\frac{\sinh(vt)}{\sinh(t/2)}-2v> 0\hspace{0.5cm}\left(v>\frac{1}{2}\right).\nonumber
\end{eqnarray}
Therefore 
\begin{eqnarray}\label{e}
\left|\log\left|\frac{\Gamma\left(\frac{1}{2}+u-v\right)u^{2v}}{\Gamma\left(\frac{1}{2}+u+v\right)}\right|\right|&\leq&\int_{0}^{\infty}\frac{e^{-t\Re u}}{t}\left|\frac{\sinh(tv)}{\sinh(t/2)}-2v\right|dt\nonumber
\end{eqnarray}

\begin{eqnarray}
&=&\left\{ \begin{array}{ll}
         \log\frac{\Gamma\left(\frac{1}{2}+\Re u+v\right)}{\Gamma\left(\frac{1}{2}+\Re u-v\right)(\Re u)^{2v}} & \mbox{$\left(0<v\leq \frac{1}{2}\right)$}\\
        -\log\frac{\Gamma\left(\frac{1}{2}+\Re u+v\right)}{\Gamma\left(\frac{1}{2}+\Re u-v\right)(\Re u)^{2v}} & \mbox{$\left(v>\frac{1}{2}\right)$}\end{array} \right.\nonumber\\
        &=&\left|\log\frac{\Gamma\left(\frac{1}{2}+\frac{\alpha}{2}\left(\delta+p\right)\right)}{\Gamma\left(\frac{1}{2}+\frac{\alpha}{2}\left(\delta-p\right)\right)(\alpha\delta/2)^{\alpha p}}\right|\nonumber\\
        &=&J_p(\alpha,\delta)\nonumber
\end{eqnarray}
and (\ref{ratiomod2}) gives 
\begin{eqnarray}\label{e2}
e^{-J_p(\alpha,\delta)/p}\left|c+iy\right|^{-\alpha}\leq |h(\sigma+iy)|^{1/p}\leq e^{J_p(\alpha,\delta)/p}\left|c+iy\right|^{-\alpha}.
\end{eqnarray}

On the lines $\Re z=\rho$ and $\Re z=\tau$, the calculation is the same as above. Applying Gabriel's theorem to $g=fh$ with 
\begin{eqnarray}
\alpha> \max\left(\frac{\mu(\rho)}{q},\frac{\mu(\tau)}{r}\right)\nonumber
\end{eqnarray}
to ensure that $g(z)=o(1)$ uniformly in the strip, (\ref{e2}) gives
\begin{eqnarray}\label{better}
e^{-J_p(\alpha,\delta)}\|f_{\sigma}\|_{1/p,\alpha,A} \leq e^{\phi J_q(\alpha,\delta)+(1-\phi)J_r(\alpha,\delta)}\|f_{\rho}\|^{\phi}_{1/q,\alpha,A}\|f_{\tau}\|^{1-\phi}_{1/r,\alpha,A}\nonumber
\end{eqnarray}
which is (\ref{wg3}).

For the upper bound, firstly Wendel's inequality gives 
\begin{eqnarray}\label{wendy}
J_p(\alpha,\delta)\leq\log\left(1+\frac{1-\alpha p}{\alpha \delta}\right) \alpha p\leq \log\left(1+\frac{1}{\alpha \delta}\right)\alpha p\hspace{0.5cm}(0\leq \alpha p\leq 1).
\end{eqnarray}
When $\alpha p\geq 1$, 
\begin{eqnarray}
J_p(\alpha,\delta)&=&-\log\frac{\Gamma\left(\frac{1}{2}+\frac{\alpha}{2}\left(\delta+p\right)\right)}{\Gamma\left(\frac{1}{2}+\frac{\alpha}{2}\left(\delta-p\right)\right)(\alpha\delta/2)^{\alpha p}}\nonumber\\
&=&\int_{-\alpha p/2}^{\alpha p/2}\left(\log\left(\frac{\alpha \delta}{2}\right)-\frac{\Gamma'}{\Gamma}\left(\frac{1}{2}+\frac{\alpha\delta}{2}+u\right)\right)du\nonumber\\
&=&\int_{-\alpha p/2}^{\alpha p/2}\left(\log\left(\frac{\frac{\alpha \delta}{2}}{\frac{\alpha \delta}{2}+u}\right)+\log\left(\frac{\alpha \delta}{2}+u\right)-\frac{\Gamma'}{\Gamma}\left(\frac{1}{2}+\frac{\alpha\delta}{2}+u\right)\right)du\nonumber
\end{eqnarray}

\begin{eqnarray}
&\leq&\int_{-\alpha p/2}^{\alpha p/2}\log\left(\frac{\frac{\alpha \delta}{2}}{\frac{\alpha \delta}{2}+u}\right)du\nonumber\\ 
&=&\left(1-\frac{1+v}{2v}\log(1+v)+\frac{1-v}{2v}\log(1-v)\right) \alpha p\hspace{1cm}\left(v=\frac{p}{\delta}\right)\nonumber\\
&=&g(v) \alpha p,\nonumber
\end{eqnarray}
say. Here $g(v)$ is increasing on $0<v<1$ so 
\begin{eqnarray}\label{ab}
J_p(\alpha,\delta)\leq (1-\log2)\alpha p\hspace{1cm}(\alpha p\geq 1).
\end{eqnarray}\\
Adding (\ref{wendy}) and (\ref{ab}) we have 
\begin{eqnarray}
J_p(\alpha,\delta)\leq \left(\log\left(1+\frac{1}{\alpha \delta}\right)+1-\log 2\right)\alpha p\hspace{1cm}(\alpha p\geq 0)\nonumber
\end{eqnarray}
so
\begin{eqnarray}
&&J_p(\alpha,\delta)+\phi J_q(\alpha,\delta)+(1-\phi)J_r(\alpha,\delta)\nonumber\\
&\leq&\left(\log\left(1+\frac{1}{\alpha \delta}\right)+1-\log 2\right)\alpha(p+\phi q+(1-\phi)r)\nonumber\\
&=&\left(\log\left(1+\frac{1}{\alpha \delta}\right)+1-\log 2\right)2\alpha p\nonumber
\end{eqnarray}
which is (\ref{K}).

\end{document}